\documentclass[11pt,a4paper,oneside,reqno]{amsart}
\usepackage[T1]{fontenc}
\usepackage{lmodern}
\usepackage{amssymb,booktabs,microtype}
\usepackage[a4paper,textwidth=159mm,top=24mm,bottom=24mm,
            headheight=13pt,headsep=6mm,footskip=11mm]{geometry}
\usepackage[unicode,bookmarksnumbered,hidelinks]{hyperref}
\hypersetup{
  pdftitle={Wan's conjectures on non-exceptional polynomials and non-permutation polynomials},
  pdfsubject={Manuscript version 8. Wan's Conjecture 6.6 and ground-field collisions},
  pdfkeywords={exceptional polynomials, Artin-Schreier reduction, finite fields, exponential sums}}
\allowdisplaybreaks[1]
\numberwithin{equation}{section}

\newtheorem{theorem}{Theorem}[section]
\newtheorem{corollary}[theorem]{Corollary}
\newtheorem{proposition}[theorem]{Proposition}
\newtheorem{lemma}[theorem]{Lemma}
\theoremstyle{remark}
\newtheorem{remark}[theorem]{Remark}

\newcommand{\F}{\mathbb F}
\newcommand{\Z}{\mathbb Z}
\newcommand{\Q}{\mathbb Q}
\newcommand{\Tr}{\operatorname{Tr}}
\newcommand{\Gal}{\operatorname{Gal}}
\newcommand{\wpas}{\wp}
\newcommand{\red}{\rho}
\newcommand{\ord}{\operatorname{ord}}
\newcommand{\doi}[1]{\href{https://doi.org/#1}{doi:\,\nolinkurl{#1}}}
\newcommand{\arx}[1]{\href{https://arxiv.org/abs/#1}{arXiv:\,#1}}

\title[Wan's conjectures]
      {Wan's conjectures on non-exceptional polynomials and non-permutation polynomials}

\author{Xu Song}
\address{School of Mathematical Sciences, Hebei Normal University, Shijiazhuang, Hebei 050024, China}
\email{songx@hebtu.edu.cn}

\author{Wei Xiong}
\address{School of Mathematics\\ Hunan University\\ Changsha, Hunan 410082\\ China.}
\email{weixiong@amss.ac.cn}

\date{13 December 2026}
\subjclass[2020]{11T06, 11T23, 14H30}
\keywords{Finite fields, exceptional polynomials, permutation polynomials, Artin--Schreier reduced degree, exponential sums}

\begin{document}
\begin{abstract}
Let \(k=\F_q\) be a finite field of $q$ elements and of  characteristic \(p\). We prove a conjecture of  Wan  on non-exceptional polynomials
without the classification of finite simple groups: If \(r>1\), \(\gcd(r,q-1)>1\), and if \(p\ge 2(r-1)^2+1\), then \(f+h^p-h\) is
non-exceptional over \(k\) for every degree-\(r\) polynomial \(f\) over \(k\)  and
every polynomial \(h\) over \(k\). This is  achieved by establishing a factorization theorem for exceptional polynomials. A stronger conjecture of Wan claims that all the above \(f+h^p-h\) are non-permutation polynomials over \(k\) once \(p\) is sufficiently large compared
to \(r\). We show that, for \(2\le r<p-2\), this holds for  at least a proportion \(1-1/q\) of the degree-\(r\) polynomials over \(k\). We also recover the known case \(r\mid p-1\) previously established by Wan.
\end{abstract}
\maketitle

\section{Introduction}\label{sec:intro}

Let \(k=\F_q\) be a finite field of \(q\) elements and of  characteristic \(p\), assume \(q=p^m\), and fix an algebraic closure \(\bar k\) of \(k\). For a positive integer \(n\),  let
\(k_n=\F_{q^n} \subset \bar k\) be the degree-$n$ extension field of \(k\).
A polynomial over \(k\) is called \emph{exceptional} if it permutes \(k_n\)
for infinitely many \(n\). In a recent paper \cite{Wan}, Wan asks how exceptionality behaves when one adds an Artin--Schreier difference \(\wpas(h)=h^p-h\). In particular, he  conjectures  that  for a degree-\(r\) polynomial \(f\) with \(\gcd(r,q-1)>1\), \(f+\wpas(h)\) is non-exceptional for every \(h\in k[X]\) once the characteristic \(p\) is sufficiently large compared
to \(r\)~(see \cite[Conjecture~6.6, p.~14]{Wan}). In this paper, we show that Wan's conjecture holds for \( p\ge 2(r-1)^2+1\).

\begin{theorem}[Wan's Conjecture 6.6]\label{th:wan}
Let \(r>1\) be an integer with  \(\gcd(r,q-1)>1\). If
\begin{equation}
                       p\ge 2(r-1)^2+1,                         \label{eq:bound}
\end{equation}
then \(f+h^p-h\) is non-exceptional over \(\F_q\) for every degree-\(r\) polynomial
\(f\in \F_q[X]\)  and every polynomial \(h\in\F_q[X]\).
\end{theorem}

\begin{remark} 
The companion manuscript~\cite{Sharp}
proves the sharp uniform bound \(p>2r-1\). Its proof uses the monodromy
theorem of Fried, Guralnick and Saxl~\cite{FGS}, which depends on the
classification of finite simple groups. More precisely, for \(p\ge5\)
the proposition forces the reduced degree \(1<r<p\) of an exceptional
polynomial with \(\gcd(r,q-1)>1\) to satisfy \(r\ge(p+1)/2\).
Since \(f+\wpas(h)\) has reduced degree \(r\) by~\eqref{eq:reduced},
this gives a short proof whenever \(p>2r-1\). Under~\eqref{eq:bound}
the only remaining case is \(r=2,\ p=3\), covered by the divisibility
case of Corollary~\ref{cor:ground}.

Here we prove Theorem~\ref{th:wan} independently of~\cite{Sharp}.
Our argument gives the factorization \(P=c+L\circ g\) in
Theorem~\ref{th:factor} and a separate criterion for collisions over the
ground field. Section~\ref{sec:degrees} compares the ranges in detail.
\end{remark}

The bound in Theorem~\ref{th:wan} includes equality and is independent of \(m\) and \(\deg h\). The famous Carlitz--Wan conjecture asserts that every exceptional polynomial
over \(\F_q\) is of degree coprime to \(q-1\) (\cite{Cav, Wan93}).
Fried, Guralnick and Saxl proved the odd case (i.e. Carlitz's original odd-degree conjecture) using the classification of finite simple
groups~\cite{FGS}. Lenstra proved the Carlitz--Wan conjecture without the
classification~\cite{CF}. Further proofs are due to Ding, Xiong and
Zhang~\cite{DXZ} and to Hu and Zhang~\cite{HZ}. In the present problem
the perturbation by adding \(\wpas(h)=h^p-h\) can erase the ordinary-degree obstruction. For example,
take \(r=4\), \(p=19\) and \(h=X^{19^a}\) with \(a\ge0\). Then for every
quartic \(f\), the ordinary degree of \(f+\wpas(h)\) is \(19^{a+1}\),
coprime to \(19^m-1\) for all \(m\), whereas \eqref{eq:bound} holds at
equality. The degree that survives the perturbation is the
Artin--Schreier reduced degree defined in Section~\ref{sec:reduction}.

Wan also conjectures (see \cite[Conjecture~6.5, p.~14]{Wan})  that  for a degree-\(r\) polynomial \(f\) with \(\gcd(r,q-1)>1\), \(f+\wpas(h)\) is  not a permutation polynomial over \(\F_q\)  for every \(h\in k[X]\) once the characteristic \(p\) is sufficiently large compared
to \(r\). This conjecture asks for two distinct elements of \(k\) with the same value of \(f+\wpas(h)\), and we call such a pair a \emph{collision}. Non-exceptionality gives a collision on every
sufficiently large \(k_n\). Put \(N=p-1\) and write \([X^a]G\) for the
coefficient of \(X^a\) in a polynomial \(G\). Then we have the following criterion for ground-field collisions.

\begin{corollary}\label{cor:ground}
Assume \(f\in k[X]\) is a degree-\(r\) polynomial with \(2\le r<p\), and put \(F=f-f(0)\), \(N=p-1\).
If there is an integer $K$ with \(1\le K<3N/(2r)\) such that
\begin{equation}
                             [X^N]F^K\ne0,                      \label{eq:test}
\end{equation}
then \(f+h^p-h\) has a collision on every finite extension field \(E\) of
\(k\) for every polynomial \(h\in E[X]\) (i.e. \(f+h^p-h\) is not a permutation polynomial over \(E\)).

Set \(k_*=\lceil N/r\rceil\) and \(H_r(f)=[X^N]f^{k_*}\). If \(r\mid N\), then every degree-\(r\) polynomial has this collision
property.  If \(r\nmid N\) and \(2\le r<p-2\), then the same property
holds whenever \(H_r(f)\ne0\). Exactly a proportion \(1-1/q\) of
degree-\(r\) polynomials over \(k\) satisfy this coefficient condition.
\end{corollary}

The short-power bound \(K<3N/(2r)\) already gives the proportion for
\(3N>4r\), including the linear range \(p>2r-1\). An integer
estimate in Lemma~\ref{lem:moment} extends the first-coefficient
conclusion to every \(2\le r<p-2\), for arbitrary \(\gcd(r,q-1)\).

For \(q=p^m\) and \(\gcd(r,q-1)>1\), Wan~\cite[Theorem~1.1]{WanN}
proves nonvanishing of the canonical exponential sum for every
degree-\(r\) polynomial when \(p>r^{4m}\). By~\cite[Proposition~6.1]{Wan},
this yields Conjecture~6.5 in that range. Wan also gives a criterion
uniform in \(m\) under hypotheses on geometric monodromy~\cite[Theorem~1.2]{WanN}.
The coefficient conditions in Corollary~\ref{cor:ground} require no
monodromy hypothesis and give collisions over every finite extension of \(k\).

The contents of this paper are as follows.
In Section~\ref{sec:reduction} we introduce the Artin--Schreier reduced degree, state the factorization theorem  and then deduce Theorem~\ref{th:wan}. In Section~\ref{sec:local}, we use ramification at infinity to recover
\(r\) from the exponents of the exceptional polynomial, and we use L\"uroth's
theorem to give a common right factor whose degree divides \(r\).
In Section~\ref{sec:interp}, we use interpolation to produce a coefficient to
which the  exponential-sum estimate of Section~\ref{sec:moment} applies. In Section~\ref{sec:moment} we give a criterion for the nonvanishing of  exponential sums and use this criterion to prove Corollary  \ref{cor:ground}.
In Section~\ref{sec:factor} we use an additive character to make the
outer factor to be additive, and give a proof of the factorization theorem of Section~\ref{sec:reduction}.
In Section~\ref{sec:sharp} we give the sharp threshold in degree three and
the remaining obstruction to a classification-free proof in the full
linear range.

In particular, the proof of Theorem~\ref{th:wan} reduces exceptionality in reduced
degree \(r\) to exceptionality in ordinary degree \(r\), and is given in Section~\ref{sec:reduction} (modulo the proof of the factorization theorem given in Section~\ref{sec:factor}); and the proof of Corollary \ref{cor:ground} is given in Section~\ref{sec:moment}.

\section{The Artin--Schreier reduced degree and the factorization theorem}\label{sec:reduction}
We first define the Artin--Schreier reduced degree of a polynomial.
The relevant degree is defined in the additive quotient
\(k[X]/(k+\wpas(k[X]))\). For a fixed polynomial \(P \in k[X]\), first discard its
constant and replace each term \(aX^{jp^i}\) (with \(p\nmid j\)) by
\(a^{p^{-i}}X^j\), where \(p^{-i}\) denotes the inverse Frobenius on
\(k\), and then collect like terms and denote the resulting polynomial by \(\red(P)\).
This is the unique representative with zero constant term supported on
exponents prime to \(p\). A nonzero difference of two such representatives
cannot have the leading degree of a nonconstant \(\wpas(h)\), which
is divisible by \(p\). The map \(\red\)  is \(\F_p\)-linear and can
fail to be \(k\)-linear over a proper extension, since
\(\red(aX^p)=a^{p^{-1}}X\). Put \(\delta(P)=\deg\red(P)\), with
\(\delta(P)=0\) when \(\red(P)=0\). Call \(\delta(P)\) the \emph{Artin--Schreier reduced degree} of \(P\). In particular,
\begin{equation}
  \delta\bigl(f+\wpas(h)\bigr)=r
  \quad\text{for all \(h\in k[X]\) whenever \(1\le\deg f=r<p\)}.
                                                               \label{eq:reduced}
\end{equation}
A polynomial of the form
\(L(T)=\sum_i b_iT^{p^i}\) with \(b_i\in k\) is called an \emph{additive polynomial} over \(k\).

Recall \(N=p-1\). For \(s\ge2\) put \(U_s(N)=\lfloor(N+(s-1)^2)/s\rfloor\). Consider the following hypothesis:
\begin{equation}
             N\ge (s-1)^2,\qquad 2s\,U_s(N)<3N.               \label{eq:integer}
\end{equation}

Then we have the following factorization theorem (its proof is given in Section~\ref{sec:factor}).
\begin{theorem}\label{th:factor}
Let \(P\in k[X]\) be an exceptional polynomial over $k$ and suppose \(1<r=\delta(P)<p\).
If \(r\mid N\) or \eqref{eq:integer} holds at \(s=r\), then there
are \(c\in k\), an additive polynomial
\(L\in k[T]\), and a polynomial \(g\in k[X]\) of ordinary degree
\(r\) such that
\[
                           P(X)=c+L\bigl(g(X)\bigr).
\]
Both \(g\) and \(L\) are exceptional over \(k\). In particular the
conclusion holds under \eqref{eq:bound} (i.e. \(p\ge 2(r-1)^2+1\)).
\end{theorem}

The numerical hypothesis \eqref{eq:integer}  has two useful properties. First, it
passes to every divisor \(s\ge2\) of \(r\). If \eqref{eq:integer} holds at \(r\) and \(s\) is a
proper divisor of $r$, then \(2s\le r\), so
\(N\ge(r-1)^2>2(s-1)^2\) and \(2sU_s(N)\le2N+2(s-1)^2<3N\).

Second, \(N\ge2(s-1)^2\) implies \eqref{eq:integer}, including at
equality. For strict inequality,
\((N+(s-1)^2)/s<3N/(2s)\). At equality the two sides are
\(3(s-1)^2/s\), which is an integer only if \(s\mid3\).
The sole possibility \(s=3\) would give \(p=9\).
Thus the floor in \(U_s(N)\) gives the strict inequality at every
prime endpoint.

Our main result, Theorem~\ref{th:wan}, follows from the above factorization theorem.

\begin{proof}[Deduction of Theorem~\ref{th:wan}]
Note that condition~\eqref{eq:bound} implies \(r<p\). If \(f+\wpas(h)\) were
exceptional, \eqref{eq:reduced} and Theorem~\ref{th:factor} would give
an exceptional \(g\) of ordinary degree \(r\). Since \(\gcd(r,q-1)>1\), there is a
nontrivial \(r\)-th root of unity \(\xi\in k\). The projective
closure of the plane curve
\[
                    \frac{g(X)-g(Y)}{X-Y}=0
\]
has a smooth \(k\)-point \([\xi:1:0]\) at infinity. Indeed, the
restriction to the line at infinity, in the chart \(Y=1\), is a
nonzero scalar times \((X^r-1)/(X-1)\), and \(\xi\) is a simple
root since \(p\nmid r\). Thus the partial derivative in \(X\) is nonzero
there. The unique geometric component \(C\) through this rational smooth
point is fixed by Frobenius. Write \(d_C=\deg C\). Its normalization has
genus at most \((d_C-1)(d_C-2)/2\). Neither the line at infinity nor the
diagonal is a component (on the diagonal the quotient is \(g'\ne0\)).
Each line cuts a divisor of degree \(d_C\) on the normalization, so at
most \(2d_C\) geometric points lie above the excluded lines. By the
Hasse--Weil bound~\cite[Theorem~5.2.3, p.~198]{Stich}, at least
\[
      q^n+1-(d_C-1)(d_C-2)q^{n/2}-2d_C
\]
rational points of the normalization over \(k_n\) remain after removing
the preimages of the two lines.
For all sufficiently large \(n\) this lower bound is positive. The image
of any remaining point is an affine off-diagonal pair over \(k_n\).
\end{proof}

Next we investigate which reduced degrees occur.
\begin{corollary}\label{cor:range}
Assume \(1<r<p\) satisfies the condition of Theorem~\ref{th:factor}.
Then \(r\) occurs as the reduced degree of an exceptional polynomial
over \(k=\F_q\) if and only
if \(\gcd(r,q-1)=1\). In particular, no divisor \(r>1\) of \(p-1\),
including \(p-1\) itself for odd \(p\), occurs over any such \(k\).
\end{corollary}
\begin{proof}
Necessity follows by applying the preceding difference-curve argument
to the right factor \(g\) in Theorem~\ref{th:factor}. For
\(\gcd(r,q-1)=1\), use \(X^r\). Since \(\gcd(r,p)=1\), \(q\) is invertible
modulo \(r\). For every \(n\equiv1\pmod{\ord_r(q)}\) we have
\(\gcd(r,q^n-1)=1\), so \(X^r\) permutes \(k_n\).
\end{proof}

Now we can show the following extended range for Wan's Conjecture 6.6.
\begin{corollary}\label{cor:extended}
Assume \(1<r<p\) and \(\gcd(r,q-1)>1\). If \(r\mid p-1\) or
\eqref{eq:integer} holds at \(s=r\), then \(f+h^p-h\) is
non-exceptional over \(k\) for every degree-\(r\) polynomial
\(f\in k[X]\) and every \(h\in k[X]\).
\end{corollary}
\begin{proof}
Equation~\eqref{eq:reduced} gives \(\delta(f+\wpas(h))=r\).
Corollary~\ref{cor:range} excludes this reduced degree for an
exceptional polynomial over \(k\).
\end{proof}

Reduced degree one is realized by \(X\). If \(\delta(P)=0\), then
\(P=c+\wpas(h)\), so its values on each \(k_n\) all have the same
absolute trace. Surjectivity of the trace shows that \(P\) permutes
none of these fields.

\section{Ramification at infinity and a common right factor}\label{sec:local}
Let $P$ be a nonconstant polynomial over $k$.
Regroup the nonconstant terms of \(P\) as
\begin{equation}
  P(X)=c+\sum_{\substack{j\ge1\\p\nmid j}}L_j(X^j),\qquad
  L_j(U)=\sum_{i\ge0}a_{ji}U^{p^i},\qquad
  D=\max\{j:L_j\ne0\}.                                     \label{eq:chains}
\end{equation}
All sums are finite. For a general polynomial the terms with index
\(D\) can cancel in \(\red(P)\). We show that exceptionality prevents
this cancellation, even after scalar multiplication.

First we study the ramification at infinity.
\begin{lemma}\label{lem:fixed}
Suppose \(P\) is an exceptional polynomial over $k$ and \(P'\ne0\). Put \(t=P(x)\) for
transcendental \(x\), and let \(\Sigma\) be the splitting field of
\(P(X)-t\) over \(K_\infty=k((1/t))\). Let \(\Omega\) be the root set,
\(\Gamma=\Gal(\Sigma/K_\infty)\), and \(I\) its inertia subgroup. Then each
element of \(\Gamma\) acting by \(z\mapsto z^q\) on the residue field
fixes exactly one element of \(\Omega\) and exactly one block of
every \(\Gamma\)-invariant partition of \(\Omega\).
\end{lemma}

\begin{proof}
Inside \(\Sigma\), let \(\Sigma_0=k(t)(\Omega)\) have constant field
\(k_0\). The arithmetic and geometric groups acting on \(\Omega\) are
\(A=\Gal(\Sigma_0/k(t))\) and \(G=\Gal(\Sigma_0/k_0(t))\).
The classical exceptionality criterion says that every element of \(A\)
in the coset above \(z\mapsto z^q\) in \(A/G=\Gal(k_0/k)\) fixes
exactly one element of \(\Omega\)~\cite[Lemma~3.3]{GMS}.
Geometrically, the generic fiber of \(P(X)=P(Y)\) splits into ordered
pairs of roots. Since \(\Sigma_0\) is regular over \(k_0\), descent
over \(\bar k(t)\) groups the pairs into \(G\)-orbits. Closing each
orbit gives a geometric component. Frobenius permutes these orbits,
and an invariant off-diagonal orbit would give a component over \(k\)
and collisions on all large extensions. Thus no element of the coset
can fix two roots. Since \(P(X)-t\) is irreducible over \(k_0(t)\),
\(G\) is transitive on \(\Omega\). Orbit-counting gives one fixed
root on average in the coset, proving the criterion here.
Restriction embeds \(\Gamma\)
in \(A\). Since reduction embeds \(k_0\) in the residue field, every
lift of residue Frobenius restricts to \(z\mapsto z^q\) on \(k_0\).
It therefore belongs to the required coset and fixes one root.

Inertia is transitive on \(\Omega\). Indeed, if the  discrete valuation of \(1/t\) satisfies \(v(1/t)=1\), then every root has value \(-1/\deg P\). The unramified field \(\Sigma^I\)
has integral value group, so adjoining one root to it already has
degree at least \(\deg P\). Now consider any \(\Gamma\)-invariant
partition into \(b\) blocks, including partitions that do not extend
to \(A\). Inertia is transitive on its blocks. In the coset of
residue-Frobenius lifts, exactly \(|I|/b\) elements fix a specified
block, by orbit--stabilizer. The average number of fixed blocks is
therefore one. Each lift already fixes the block of its fixed root,
so each fixes exactly one. This is the block action in the local
fixed-point criterion of Ding, Xiong and Zhang~\cite[Theorems~3.3 and 4.5(9)]{DXZ}.
\end{proof}

\begin{proposition}\label{prop:local}
If \(P\) is an exceptional polynomial over \(k\), then \(L_D\) permutes \(k\) and
\(\delta(aP)=D\) for every \(a\in k^\times\). In particular, \(\delta(P)=D\).
\end{proposition}
\begin{proof}
First assume \(P'\ne0\), and use the local splitting field above. Let \(v\) be the discrete valuation.
Choose \(x\in\Omega\), rescale the valuation so \(v(x)=-1\) and \(v(t)=-\deg P\), and
choose a lift \(\Phi\) of residue Frobenius fixing \(x\). Such a
lift exists by inertia transitivity. On \(\Omega\) consider the
\(\Gamma\)-invariant partition
\[
          u\sim w\qquad\Longleftrightarrow\qquad v(u-w)>D-1.
\]
The ultrametric inequality gives transitivity of this relation.
With \(X=x+x^{1-D}Z\), reduction of the coefficients modulo the
valuation ideal gives
\begin{equation}
        \overline{P(x+x^{1-D}Z)-P(x)}=D L_D(Z).              \label{eq:local}
\end{equation}
In the expansion of \((x+x^{1-D}Z)^j-x^j\), the term of order
\(\ell\ge1\) has coefficient \(\binom j\ell x^{j-D\ell}\).
Only \(j=D,\ \ell=1\) can survive reduction. Equation~\eqref{eq:local}
follows on taking the \(p^i\)-th powers in \eqref{eq:chains}.

Every zero of \(L_D\), including a multiple zero, occurs as the
residue of an integral root of the polynomial before reduction.
To see this, factor that polynomial over \(\Sigma\). Write each factor
with a nonintegral root \(z\) as \(1-Z/z\), absorbing the scalar
into the front coefficient. Keep \(Z-z\) for the integral roots.
The product of these normalized factors has nonzero reduction, so
the front coefficient is a unit by \eqref{eq:local}. Reducing the
factorization proves the assertion.

Thus a zero \(z_0\in k\) labels a nonempty block of roots \(u\)
for which \(x^{D-1}(u-x)\) has residue \(z_0\). The block is fixed
by \(\Phi\) because \(\Phi(x)=x\) and \(z_0^q=z_0\). The root
\(z_0=0\) labels the block of \(x\). Lemma~\ref{lem:fixed}
excludes a second fixed block, so \(L_D\) has trivial kernel on
\(k\). It is an \(\F_p\)-linear map on a finite space and hence a
bijection. If \(P'=0\), write \(P=Q^{p^a}\) with \(Q'\ne0\).
Frobenius permutes every extension, so \(Q\) is exceptional.
The index \(D\) is unchanged and the top additive polynomial of
\(P\) is the \(p^a\)-th power of that of \(Q\). This handles the
inseparable case.

The coefficient of \(X^D\) in \(\red(aP)\) is
\(b_D(a)=\sum_i(aa_{Di})^{p^{-i}}\). For \(u\in k\),
\[
       \Tr_{k/\F_p}\bigl(aL_D(u)\bigr)
          =\Tr_{k/\F_p}\bigl(b_D(a)u\bigr).
\]
Surjectivity of \(L_D\) and nondegeneracy of the trace pairing give
\(b_D(a)\ne0\) for \(a\ne0\). All other indices in
\eqref{eq:chains} are smaller than \(D\).
\end{proof}

There is an obstruction for every \(1<r<p\).
\begin{corollary}\label{cor:support}
Let \(f,h\in k[X]\) with \(1<\deg f=r<p\). If a nonzero term of \(h\) has
exponent \(jp^i\) with \(p\nmid j\) and \(j>r\), then
\(f+\wpas(h)\) is non-exceptional over \(k\).
\end{corollary}
\begin{proof}
For the largest such \(j\), write the terms of \(h\) in that chain
as \(A_j(X^j)\). They contribute \((A_j^p-A_j)(X^j)\ne0\), while
\(f\) has no term in that chain. Thus the largest index in
\eqref{eq:chains} is greater than \(\delta(f+\wpas(h))=r\),
contrary to Proposition~\ref{prop:local} for an exceptional polynomial.
\end{proof}

Now we  use L\"uroth's theorem to give a common right factor whose degree divides $r$.
\begin{lemma}\label{lem:right}
Let \(P\) be an exceptional polynomial over $k$ and let \(1<r=\delta(P)<p\). Then there exist
\(c\in k\), \(g\in k[X]\), and \(B_0,\dots,B_\ell\in k[T]\), with
\(g(0)=B_i(0)=0\), such that
\[
 P=c+W(g), \qquad W(T)=\sum_{i=0}^{\ell} B_i(T)^{p^i}.
\]
If we let \(s=\max_i\deg B_i\), then \(s\deg g=r\) and
\(k(B_0(T),\ldots,B_\ell(T))=k(T)\). Moreover, both \(g\) and \(W\) are
exceptional over \(k\).
\end{lemma}
\begin{proof}
Regrouping \eqref{eq:chains} by powers of Frobenius gives
\[
  P(X)=c+\sum_{i=0}^\ell H_i(X)^{p^i},\qquad
  H_i(X)=\sum_{p\nmid j}a_{ji}^{\,p^{-i}}X^j.
\]
The \(H_i\in k[X]\) vanish at zero, and
\(\max_i\deg H_i=D=\delta(P)=r\) by Proposition~\ref{prop:local}.
Let \(F_0=k(H_0,\ldots,H_\ell)\subset k(X)\).
Then L\"uroth's theorem (see \cite[Proposition 3.5.9. p.~107]{Stich}) says that \(F_0\) is rational over \(k\). Let \(v_\infty\)
be the pole of \(X\) and let \(w\) be its restriction to \(F_0\).
The residue field at \(w\) lies between \(k\) and the residue field \(k\)
at \(v_\infty\), so \(w\) is rational. A nonconstant \(H_i\) has a pole at
\(w\), and every place above \(w\) is therefore a pole of that polynomial.
Thus \(v_\infty\) is the only one. Choose a coordinate \(g\) on the
rational curve of \(F_0\) that sends \(w\) to infinity, by a
fractional linear transformation over \(k\). Its only pole in \(k(X)\)
is at \(v_\infty\), so \(g\in k[X]\). Each \(H_i\) has no other pole in
\(F_0=k(g)\), and hence belongs to \(k[g]\).

Translate \(g\) to arrange \(g(0)=0\), and write \(H_i=B_i(g)\)
with \(B_i(0)=0\). Put \(s=\max_i\deg B_i\).
The degrees and the field generated by the \(B_i\) satisfy
\[
           s\deg g=r,\qquad k(B_0(T),\ldots,B_\ell(T))=k(T).
\]
The second follows from \(k(H_0,\ldots,H_\ell)=k(g)\) by replacing
the transcendental element \(g\) by \(T\). It continues to hold
over \(\bar k\). Writing \(W(T)=\sum_iB_i(T)^{p^i}\), we have
\(P=c+W(g)\). On each finite extension permuted by \(P\), \(g\)
is injective and \(W\) surjective, so both factors are exceptional.\qedhere
\end{proof}

\section{Interpolation at degree \texorpdfstring{\(p-1\)}{p minus one}}
\label{sec:interp}

The outer polynomial in Lemma~\ref{lem:right} is expressed in
generators of the full rational function field. Their individual
degrees can still have a common divisor. Interpolating on a generic
fiber produces a short product of generators with a nonzero
coefficient at \(X^N\) (here $N=p-1$ as usual).

\begin{lemma}\label{lem:interp}
Let \(\kappa\) be an algebraically closed field of characteristic \(p\). Suppose
\(B_0,\ldots,B_\ell\in \kappa[X]\) generate \(\kappa(X)\) as a field over
\(\kappa\), and let \(s=\max_i\deg B_i\), where \(2\le s<p\).
If \(N\ge(s-1)^2\), then there are integers \(e_i\ge0\) with
\begin{equation}
       1\le K=\sum_i e_i \le U_s(N),\qquad
       [X^N]\prod_i B_i(X)^{e_i}\ne0.                 \label{eq:interp}
\end{equation}
\end{lemma}
\begin{proof}
Choose a monic polynomial \(H\) of degree \(s\) in the \(\kappa\)-linear
span of the \(B_i\). For transcendental \(Y\), let \(x_1,\ldots,x_s\)
be the roots of \(H(X)-Y\). They are distinct since \(s<p\).
For each pair \(x_i,x_j\), some \(B_\nu\) distinguishes their
values. Otherwise the two embeddings of \(\kappa(X)/\kappa(H)\) would agree
on a generating set. A linear combination \(J\) of the \(B_i\)
can distinguish all the \(x_i\), since the excluded choices lie in
a finite union of proper linear subspaces over the infinite field \(\kappa\).
Subtract a multiple of \(H\) if necessary.
The values still separate the roots and \(1\le d=\deg J\le s-1\).

Identify \(x_1=X\), so \(Y=H(X)\), and put
\[
     \Delta(X)=\prod_{\nu=2}^s\bigl(J(X)-J(x_\nu)\bigr),\qquad \beta=\deg \Delta .
\]
The product is nonzero. Its factors are integral over \(\kappa[X]\).
The stabilizer of \(X\) in the splitting field fixes their product,
so \(\Delta\) belongs to \(\kappa(X)\). Since \(\kappa[X]\) is integrally
closed, \(\Delta\in \kappa[X]\). The same argument applies after dividing
each factor by \(X-x_\nu\), since each difference quotient is
itself polynomial in \(X,x_\nu\). Hence \(H'(X)\mid \Delta(X)\).
At infinity normalize the valuation by \(v(Y)=-s\). Every \(x_i\)
has valuation \(-1\), so every factor in \(\Delta\) has pole order at
most \(d\). In particular
\begin{equation}
                         s-1\le \beta\le d(s-1)\le(s-1)^2.       \label{eq:b}
\end{equation}

For \(0\le j<s\) form
\[
 R_j(Y,V)=\sum_{i=1}^s x_i^j\prod_{\nu\ne i}\bigl(V-J(x_\nu)\bigr).
\]
The coefficients in \(V\) are symmetric in the \(x_i\), hence
polynomials in \(Y\). The coefficient of \(V^a\) has pole order at
most \(j+d(s-1-a)\). Its \(Y\)-degree is at most
\(\lfloor(j+d(s-1-a))/s\rfloor\le s-1-a\), since
\(j+d(s-1-a)\le(s-1)(s-a)<s(s-a)\). Thus the total degree
of \(R_j\) is at most \(s-1\).
Evaluation at \(Y=H(X),\,V=J(X)\) leaves just the summand with
\(x_i=X\), giving
\[
                   R_j(H(X),J(X))=X^j\Delta(X).
\]
Write \(N-\beta=sw+j\) with \(0\le j<s\). By \eqref{eq:b},
\(\beta\le(s-1)^2\le N\), so \(w\ge0\).
The polynomial \(H^w R_j(H,J)=H^w X^j \Delta\) has
ordinary degree exactly \(N\). As a polynomial in \(H,J\) it has
total degree at most
\[
         w+s-1\le (N-\beta)/s+s-1\le\bigl(N+(s-1)^2\bigr)/s .
\]
The last inequality is the only use of the lower bound \(\beta\ge s-1\)
obtained from \(H'\mid \Delta\). Expanding \(H,J\) in the \(B_i\) gives a product with nonzero
coefficient at \(X^N\). Its number of factors is an integer, so
the bound above gives \(K\le U_s(N)\).
\end{proof}

\section{Exponential sums and ground-field collisions}\label{sec:moment}
In this section, we will use  exponential sums to prove Corollary \ref{cor:ground}.

Fix a primitive \(p\)-th root of unity \(\zeta_p\). For any finite
extension field \(E\) of \(\F_p\) and any polynomial $F$ over $E$, consider the following exponential sum:
\[
 S_E(F)=\sum_{x\in E}\zeta_p^{\Tr_{E/\F_p}(F(x))}.
\]
Then the nonvanishing of \(S_E(F)\) implies that \(F\) is not a permutation polynomial over \(E\) (\cite[Proposition 5.1]{Wan}).  Note that \(S_E(f+\wpas(h))=S_E(f)\), since the absolute trace kills \(h^p-h\).
Conversely, when \(\deg f<|E|\), Wan shows (\cite[Proposition~6.1]{Wan}) that
\(S_E(f)=0\) exactly when some perturbation \(f+\wpas(h)\) permutes
\(E\). This explains the connection between his nonvanishing
conjecture and Conjecture~6.5~\cite[Conjecture~5.8, p.~12, and
Proposition~6.1, p.~13]{Wan}.

The first case of Lemma~\ref{lem:moment} follows from
Wan~\cite[Lemma~4.1]{WanN}. With \(d=\deg F\le s\), \(W=K\) and
\(N=p-1\), Wan's strict inequality \(N>2(dK-N)\) is equivalent to
\(K<3N/(2d)\). The factor \(1/K!\) is a unit since \(K<p\), and
the valuations satisfy \(v=Nv_p\). Wan also treats certain cases
of equality. We give a unified proof below. The integer estimate in
the second case can apply even when \(K>3N/(2d)\), as the example
following the proof of Corollary~\ref{cor:ground} shows.

\begin{lemma}\label{lem:moment}
Let \(E=\F_{p^M}\) be a finite field of order \(p^M\), \(F\in E[X]\), \(F(0)=0\), and \(\deg F\le s\)
with \(2\le s<p\). Put \(N=p-1\). Suppose that \([X^N]F^j\ne0\) for some \(j\ge1\),
and let \(K\) be the least such \(j\). If \(K<3N/(2s)\), or if
\(s\le p-3\) and \(K=\lceil N/s\rceil\), then \(S_E(F)\ne0\). More precisely, if the discrete valuation of \(\zeta_p-1\) satisfies  \(v(\zeta_p-1)=1\), then \(v(S_E(F))=MK\).
\end{lemma}
\begin{proof}
Let \(\mathcal O=W(E)\) be the integers of the unramified extension of
\(\Q_p\) with residue field \(E\). We work in
\(\mathcal O[1/p](\zeta_p)\). The cyclotomic extension is totally
ramified of degree \(N\), so \(v(\zeta_p-1)=1\) gives \(v(p)=N\)
and value group \(\Z\).
Write \(\widehat z\) for the Teichm\"uller lift of
\(z\in E\), with \(\widehat 0=0\). The first hypothesis gives
\(K<3N/4<N\). In the second case \(K\le N/2<N\) since
\(s\ge2\) and \(N\) is even.

\smallskip\noindent\emph{Splitting the character.}
The Artin--Hasse exponential is the integral series
\[
 \operatorname{AH}(T)=\exp\!\left(\sum_{a\ge0}\frac{T^{p^a}}{p^a}\right)
     =\prod_{\substack{n\ge1\\p\nmid n}}(1-T^n)^{-\mu(n)/n}
        \in 1+T\Z_p[[T]].
\]
The product identity follows by formal logarithms, and
\(-\mu(n)/n\in\Z_p\) gives integrality. The coefficient of \(T^e\)
equals \(1/e!\) for \(0\le e<p\). The linear coefficient is one, so
the inverse series of \(\operatorname{AH}(T)-1\), evaluated at \(\zeta_p-1\),
gives \(\gamma\in\Q_p(\zeta_p)\) with \(v(\gamma)=1\) and
\(\operatorname{AH}(\gamma)=\zeta_p\). Dwork's splitting function is
\(\theta(Z)=\operatorname{AH}(\gamma Z)\)~\cite[pp.~453--455]{Splitting}.

For \(z=\widehat u\) the identity of formal power series
\[
  \prod_{i=0}^{M-1}\operatorname{AH}(Tz^{p^i})
     =\operatorname{AH}(T)^{\,\sum_{i=0}^{M-1}z^{p^i}}
\]
follows by logarithms and \(z^{p^M}=z\). The exponent \(\tau=\sum_i z^{p^i}\)
is Frobenius-fixed, so lies in \(\Z_p\) and reduces to
\(\Tr_{E/\F_p}(u)\). At \(T=\gamma\), every series converges because
\(v(\gamma)>0\). The binomial series defining \(\operatorname{AH}(\gamma)^\tau\)
is continuous in \(\tau\), as its \(j\)-th term has valuation at least
\(j\). Approximating \(\tau\) by nonnegative integers gives
\(\prod_i\theta(z^{p^i})=\zeta_p^{\,\tau\bmod p}=\zeta_p^{\Tr_{E/\F_p}(u)}\).

\smallskip\noindent\emph{The coefficient of least valuation.}
Write \(F=\sum_{j=1}^s c_jX^j\). For \(0\le i<M\), \(n\ge0\), set
\[
 A_{i,n}(T)=[X^n]\prod_{j:c_j\ne0}
       \operatorname{AH}\!\left(T\widehat c_j^{\,p^i} X^j\right),
       \qquad C_{i,n}=A_{i,n}(\gamma).
\]
Each \(T^e\)-term uses \(e\) exponents between \(1\) and \(s\).
Thus \(A_{i,n}\in\mathcal O[T]\) has degree at most \(n\), and
its terms have \(e\ge\lceil n/s\rceil\). Hence
\(v(C_{i,n})\ge\lceil n/s\rceil\).
At \(n=N\) we claim
\begin{equation}
                             v(C_{i,N})=K.                  \label{eq:vK}
\end{equation}
For \(0\le e<p\), the coefficient \([T^e]A_{i,N}(T)\) is
\([X^N](\sum_j\widehat c_j^{\,p^i}X^j)^e/e!\). Its reduction is
the \(p^i\)-th power of \(([X^N]F^e)/e!\). If \(e<K\), then
\([T^e]A_{i,N}\in p\mathcal O\) by minimality of \(K\), so its term
at \(T=\gamma\) has valuation at least \(e+N>K\). For \(e=K\) the coefficient
is a unit. Every term with \(e>K\) has valuation at least \(e\).
This proves \eqref{eq:vK}.

\smallskip\noindent\emph{Cyclic carries.}
Put \(Q=p^M\). Multiplying the splitting identities for the monomials
and summing over the \(Q-1\) nonzero Teichm\"uller lifts gives
\begin{equation}
 S_E(F)=1+(Q-1)
  \sum_{\substack{(n_0,\ldots,n_{M-1})\in\Z_{\ge0}^{M}\\
                  \sum_i p^i n_i\equiv0\!\!\pmod{Q-1}}}
                    \prod_{i=0}^{M-1} C_{i,n_i}.             \label{eq:fourier}
\end{equation}
Summing the \((\sum_i p^i n_i)\)-th powers of the nonzero lifts
gives zero unless \(Q-1\mid\sum_i p^i n_i\). A tuple contributes
valuation at least \(\sum_i n_i/s\), so only finitely many terms lie
below any prescribed valuation. Completeness therefore permits
multiplication, summation and regrouping in \eqref{eq:fourier}. The initial \(1\)
comes from \(x=0\). Its sum with the contribution of the zero tuple
is \(Q\), of valuation \(MN\).

Each nonzero tuple gives positive integer carries \(m_0,\ldots,m_{M-1}\).
With indices taken modulo \(M\), they satisfy
\[
                   n_i=p m_{i+1}-m_i .
\]
Indeed \(m_i=(n_i+p n_{i+1}+\cdots+p^{M-1}n_{i-1})/(Q-1)\).
These rotated numerators are positive multiples of
\(Q-1\), since \(p^M\equiv1\pmod{Q-1}\). The formula also gives
the stated recurrence.

The constant cycle \(m_i=1\) has \(n_i=N\) throughout, hence
valuation \(MK\) by \eqref{eq:vK}. Suppose first that \(K<3N/(2s)\).
A step \(1\to1\) contributes exactly \(K\). An excursion from \(1\) back to \(1\) with
\(\ell\ge1\) intervening carries at least two has valuation at least
\[
    \frac{1}{s}\sum_{\text{excursion}}n_i
       \ \ge\ \frac{N(1+2\ell)}{s}
       \ \ge\ (\ell+1)\frac{3N}{2s}
       \ >\ (\ell+1)K .
\]
The first inequality sums \(p m_{i+1}-m_i\) between two endpoints
equal to \(1\). If the cycle never visits \(1\), its valuation is
at least \(2MN/s>MK\). Thus every other nonzero tuple has valuation
greater than \(MK\).

It remains to consider \(s\le p-3\) and \(K=\lceil N/s\rceil\ge3N/(2s)\).
With \(t=N/s>1\), we have \(3t/2\le\lceil t\rceil<t+1\), hence \(t<2\).
Thus \(K=2\) and \(t\le4/3\). For a step from \(a=m_i\) to
\(b=m_{i+1}\) the integer bound gives
\[
 v(C_{i,pb-a})\ \ge\ \left\lceil\frac{pb-a}{s}\right\rceil
       \ \ge\ 2+b-a+\mathbf{1}_{a\ge2}.
\]
For \(a=1\) this follows from \(pb-1>sb\). For \(a\ge2\),
\((pb-a)-s(2+b-a)=(p-s)b+(s-1)a-2s\ge p-s-2>0\).
Around the cycle the differences \(b-a\) sum to zero. The product
therefore has valuation at least \(2M+\#\{i:m_i\ge2\}\), strictly
greater than \(2M\) unless every carry is one.

In both cases \(v(Q)=MN>MK\). Since the value group is \(\Z\),
the other terms sum to an element of valuation at least \(MK+1\).
The factor \(Q-1\) is a unit, so the unique term of least valuation
in \eqref{eq:fourier} gives \(v(S_E(F))=MK\).
\end{proof}

The shortest excursion \(1\to2\to1\) has successive values
\(n_i=2p-1\) and \(n_{i+1}=p-2\). Their average is \(3N/2\),
which accounts for the cutoff in the first estimate of Lemma~\ref{lem:moment}.
The cubic example in Section~\ref{sec:sharp} shows that the sum
can vanish at that cutoff.

Now we can prove Corollary~\ref{cor:ground}.
\begin{proof}[Proof of Corollary~\ref{cor:ground}]
For any finite extension \(E/k\) and \(h\in E[X]\), trace invariance gives
\[
   S_E(f+\wpas(h))=\zeta_p^{\Tr_{E/\F_p}(f(0))}S_E(F).
\]
The coefficient in \eqref{eq:test} stays nonzero in \(E\).
Lemma~\ref{lem:moment} therefore excludes a permutation on each \(E\).

Write \(f=\sum_{i=0}^r a_iX^i\), with \(a_r\ne0\).
Since \(r(k_*-1)<N\), the binomial theorem gives
\([X^N]F^{k_*}=[X^N]f^{k_*}\). When \(r\mid N\) this coefficient
equals \(a_r^{k_*}\), and \(k_*=N/r<3N/(2r)\). Otherwise put
\(j=N-r(k_*-1)\), so \(1\le j<r\). A term using \(a_jX^j\)
already accounts for the deficit \(rk_*-N=r-j\) in the top degree.
The other \(k_*-1\) factors must then have degree \(r\). Thus
\begin{equation}
  [X^N] f^{k_*}=k_*a_r^{\,k_*-1}a_j+R(a_{j+1},\ldots,a_r).  \label{eq:firstcoef}
\end{equation}
Fix all coefficients except \(a_j\). As \(k_*<p\), exactly one of
the \(q\) choices of \(a_j\) makes \eqref{eq:firstcoef} vanish. The
complement is a Zariski-open set containing precisely the asserted
proportion of the degree-\(r\) polynomials over \(k\).

When \(H_r(f)\ne0\), the inequality \(r(k_*-1)<N\) shows that
\(k_*\) is the least \(j\) with \([X^N]F^j\ne0\). For \(r\le p-3\)
the second hypothesis of Lemma~\ref{lem:moment} now applies over
every \(E/k\).
\end{proof}

For instance, take \(f=X^8+X^2+X\) in characteristic \(11\). Here \(k_*=2>15/8=3N/(2r)\), but \([X^{10}]f^2=2\). The integer estimate gives \(v(S_E(f))=2M\) for every \(E=\mathbb F_{11^M}\), and hence a collision after every Artin–Schreier perturbation over every finite extension.

We can use the first Newton slope to recover a consequence of Blache's first-vertex theorem~\cite[\S3.3.1]{BlacheVertices}.

\begin{corollary}\label{cor:slope}
Under the hypotheses of Lemma~\ref{lem:moment}, the additive-character
\(L\)-function of \(F\) and the smooth projective curve with affine
equation \(y^p-y=F(x)\) both have first Newton slope \(K/(p-1)\),
with \(|E|\) of valuation one.

In particular, let \(F\in E[X]\) have degree \(2\le s\le p-3\), and
put \(k_*=\lceil (p-1)/s\rceil\). If \([X^{p-1}]F^{k_*}\ne0\), then
both first slopes equal \(k_*/(p-1)\).
\end{corollary}
\begin{proof}
For \([E_j:E]=j\), write \(L_F(T)=\exp(\sum_{j\ge1} S_{E_j}(F)T^j/j)
=\sum_i c_iT^i\). Since \(K<N\) and \([X^N]F^K\ne0\),
\(2\le\deg F\le s<p\). The one-variable degree formula gives
\(\deg L_F=\deg F-1\)~\cite[(8.4.2) and Lemma~8.5(i), \(n=1\)]{Deligne}.
Extension preserves \(K\), so \(v(S_{E_j}(F))=jMK\). Logarithmic differentiation gives
\(i c_i=\sum_{j=1}^i S_{E_j}(F)c_{i-j}\).
With \(c_0=1\) and \(p\nmid i\) for \(1\le i\le\deg F-1\), induction gives
\(v(c_i)\ge iMK\), with equality for \(i=1\). The first slope is
therefore \(MK/v(|E|)=K/(p-1)\). Character orthogonality and the unique
point at infinity give the zeta numerator of the curve as
\(\prod_{a\in\F_p^\times}L_{aF}(T)\). Since
\([X^N](aF)^j=a^j[X^N]F^j\), every factor has the same first slope.

For the last assertion, \(sj<N\) for \(j<k_*\). Thus subtracting
\(F(0)\) preserves \([X^N]F^{k_*}\), and Lemma~\ref{lem:moment}
applies with \(K=k_*\). Adding a constant \(c\in E\) to \(F\)
replaces \(T\) in each \(L_{aF}\) by
\(\zeta_p^{\Tr_{E/\F_p}(ac)}T\), which preserves every slope.
\end{proof}

For monic \(F\) of degree \(2\le s<p\) and curves of genus at least
three, Scholten and Zhu proved the lower bound \(k_*/N\), with equality
under the same coefficient condition when \(p>2s\)~\cite[Theorem~1.1]{SZ}.
Corollary~\ref{cor:slope} gives a direct proof of the slope equality
in Blache's range \(2\le s\le p-3\) for each \(F\) satisfying the
coefficient condition, with arbitrary leading coefficient and no genus
restriction. A change \(X\mapsto\lambda X\) making \(F\) monic over
a finite extension preserves normalized slopes and multiplies the
coefficient by \(\lambda^N\).

Blache identifies \([X^N]F^{k_*}\) as the Hasse polynomial in this range
and gives the curve's first vertex \((p-1,k_*)\) on its nonvanishing
locus~\cite[\S3.3.1]{BlacheVertices}. Since the curve's polygon is
the dilation by \(p-1\) of the polygon of \(L_F\)~\cite[\S3]{BlacheVertices},
the first segment for \(L_F\) has horizontal length one. Thus \(L_F\)
has exactly one reciprocal root of least valuation.

Lemma~\ref{lem:moment} can still apply when this Hasse polynomial
vanishes. For \(k_*<K<3N/(2s)\) it gives the first slope \(K/N\) if
\(K\) is the first surviving exponent. Section~\ref{sec:worked}
exhibits \(K=9\) with \(k_*=8\). For earlier first-slope results,
generic slopes with prescribed support, and divisibility estimates,
see respectively \cite{SZfirst}, \cite{Blache}, and \cite{AS,MM}.

\section{Scalar specialization and proof of the factorization theorem}
\label{sec:factor}

In this section we will give a proof of the factorization theorem (Theorem~\ref{th:factor}) stated in Section~\ref{sec:reduction}.

For the outer polynomial \(W=\sum_i B_i^{p^i}\) from
Lemma~\ref{lem:right}, we may choose an additive character separately
on each extension. To see the effect of this scalar, take \(a,y\in E\)
and write \(\Tr=\Tr_{E/\F_p}\). Then
\[
 \Tr\bigl(a(y^p-y)\bigr)=\Tr\bigl((a^{p^{-1}}-a)y\bigr).
\]
By the trace pairing the right side vanishes for every \(y\) exactly
when \(a\in\F_p\). For instance, \(S_E(a\wpas(X))=0\) for
\(a\notin\F_p\), whereas \(S_E(0)=|E|\).

We have the following scalar specialization.
\begin{proposition}\label{prop:scalar}
Assume that \(B_0,\ldots,B_\ell\in k[X]\) vanish at zero and let
\(s=\max_i\deg B_i\), with \(2\le s<p\). Suppose there are integers
\(e_i\ge0\) such that
\[
 1\le K=\sum_i e_i<3N/(2s),\qquad [X^N]\prod_i B_i^{e_i}\ne0.
\]
Then \(W=\sum_iB_i^{p^i}\) has a collision on \(k_n\) for every
sufficiently large \(n\). In particular this holds if the \(B_i\)
generate \(\bar k(X)\) over \(\bar k\) and \eqref{eq:integer} holds
at \(s\).
\end{proposition}
\begin{proof}
We have \(K<3N/(2s)<p\). The polynomial over \(k\)
\[
      A(T_0,\ldots,T_\ell)=[X^N]\left(\sum_i T_iB_i(X)\right)^K
\]
is nonzero. Its coefficient at \(\prod_i T_i^{e_i}\) is
\(\binom{K}{e_0,\ldots,e_\ell}[X^N]\prod_i B_i^{e_i}\), which is
nonzero since \(K<p\). Under \(T_i=t^{p^{\ell-i}}\), distinct monomials
stay distinct because each variable has exponent \(<p\). The
exponent of \(t\) records all those exponents as base-\(p\) digits.
Hence
\[
                 A_*(t)=A(t^{p^\ell},t^{p^{\ell-1}},\ldots,t)
\]
is nonzero, of degree at most \(Kp^\ell\).

In every finite extension \(E/k\) with \(|E|-1>Kp^\ell\), choose
\(t\in E^\times\) such that \(A_*(t)\ne0\). Then
\(F_t(X)=\sum_i t^{p^{\ell-i}}B_i(X)\) has degree at most \(s\),
vanishes at zero and satisfies \([X^N]F_t^K\ne0\).
Lemma~\ref{lem:moment} gives \(S_E(F_t)\ne0\). For every \(x\in E\),
invariance of the absolute trace under Frobenius gives
\[
 \Tr_{E/\F_p}\!\left(t^{p^\ell}W(x)\right)
     =\sum_i\Tr_{E/\F_p}\!\left(\bigl(t^{p^{\ell-i}}B_i(x)\bigr)^{p^i}\right)
     =\Tr_{E/\F_p}\!\left(F_t(x)\right).
\]
Thus \(S_E(t^{p^\ell}W)=S_E(F_t)\ne0\). Orthogonality excludes a
permutation by \(W\) on \(E\).

When \(\bar k(B_0,\ldots,B_\ell)=\bar k(X)\) and \eqref{eq:integer}
holds, Lemma~\ref{lem:interp} supplies such a product with
\(K\le U_s(N)<3N/(2s)\).
\end{proof}

There is also a direct criterion on the linear span of the \(B_i\).
If some \(B\) in their \(\bar k\)-span satisfies \([X^N]B^K\ne0\)
for \(K<3N/(2s)\), then expanding that power gives a product as in
Proposition~\ref{prop:scalar}. For \(p>2s-1\), this applies in
particular at \(K=\lceil N/s\rceil\) on the open set in
\eqref{eq:firstcoef} (with \(r=s\)).

For degrees dividing \(p-1\), we have the following result.
\begin{corollary}\label{cor:divides}
Assume that \(B_0,\ldots,B_\ell\in k[X]\) vanish at zero, with maximum degree
\(s\ge2\) dividing \(p-1\). Then \(W=\sum_i B_i^{p^i}\) has a collision
on every sufficiently large \(k_n\).
\end{corollary}

\begin{proof}
Choose \(B_\nu\) of degree \(s\) with leading coefficient \(b\ne0\).
For \(K=N/s\) we have \([X^N]B_\nu^K=b^K\ne0\) and
\(K<3N/(2s)\). Apply Proposition~\ref{prop:scalar}.
\end{proof}

Now we give a proof of the factorization theorem stated in Section~\ref{sec:reduction}.
\begin{proof}[Proof of Theorem~\ref{th:factor}]
Apply Lemma~\ref{lem:right} to \(P\), and retain its notation. Since
\(s\deg g=r\), the integer \(s\) divides \(r\). If \(s\ge2\), either
\(s\mid N\) or \eqref{eq:integer} holds at \(s\), by the divisor
calculation in Section~\ref{sec:reduction}. In the first case
Corollary~\ref{cor:divides} gives collisions of \(W\) on every
sufficiently large \(k_n\). In the second case the same follows from
Proposition~\ref{prop:scalar}, since the \(B_i\) generate \(\bar k(T)\).
Both conclusions contradict the exceptionality of \(W\). Thus \(s=1\)
and \(\deg g=r\). Writing \(B_i(T)=b_iT\) gives the additive outer
factor \(L(T)=\sum_i b_i^{p^i}T^{p^i}\). The exceptionality of both
factors follows from Lemma~\ref{lem:right}.
\end{proof}

In the following, we discuss the factors in tame degree.

Decompose \(g\) into indecomposable factors in \(k[X]\). Each factor
permutes every \(k_n\) on which \(g\) is bijective, and its degree divides
\(r<p\). The tame classification of Klyachko~\cite{Kly,GRZ} applies to
these exceptional factors over \(k\)~\cite[Definition~2.2 and Proposition~2.5]{Zieve}.
Up to degree-one factors over \(k\), \(g\) is a
composition of monomials \(X^u\) with \(u\) prime and \(\gcd(u,q-1)=1\),
and Dickson polynomials \(D_u(X,a)\) with \(a\in k^\times\),
\(u\) prime and \(\gcd(u,q^2-1)=1\).
Here \(D_u(Y+a/Y,a)=Y^u+(a/Y)^u\), and the factor degrees multiply to \(r\).

Conversely, take such a composition \(g\) of degree \(r<p\) and a
nonzero additive \(L(T)=\sum_i b_iT^{p^i}\) with trivial kernel on \(k\).
All factors permute a common infinite family of \(k_n\). Take \(n\equiv1\)
modulo the splitting-field degree of \(L\) over \(k\) and all the
orders of \(q\) modulo the primes \(u\). This preserves the kernel of
\(L\) and the two coprimality conditions over \(k_n\).
For a Dickson factor, the parameters \(Y,a/Y\) of each input lie in
\(k_{2n}^\times\), where taking \(u\)-th powers is injective.
The sum and product of those powers recover their unordered pair.
Furthermore \(L(g)\equiv\lambda g\bmod\wpas(k[X])\), where
\(\lambda=\sum_i b_i^{p^{-i}}\ne0\). Indeed, \(L\) permutes \(k\) and
\(\Tr_{k/\F_p}(L(y))=\Tr_{k/\F_p}(\lambda y)\).
Thus \(c+L(g)\) is exceptional of reduced degree \(r\).

\section{Examples, sharpness and the linear range}\label{sec:sharp}

\subsection{A later coefficient and primes below the quadratic bound}\label{sec:worked}

In characteristic \(47\), take \(B_0=X^6+X\) and \(B_1=X^3\).
Their degrees have a common factor, but \(B_0-B_1^2=X\). Moreover,
\[
   [X^{46}]B_0^8 B_1=8,\qquad 9<\frac{3\cdot46}{2\cdot6}=\frac{23}{2}.
\]
The coefficient comes from choosing \(X\) once and \(X^6\) seven
times in \(B_0^8\). Proposition~\ref{prop:scalar} therefore excludes
exceptionality of \(W=X^6+X+X^{141}\) over \(\F_{47}\), although
\(\gcd(141,46)=1\). Here \(47<2(6-1)^2+1=51\), so
Theorem~\ref{th:wan} does not apply. This is the \(r=6,\ p=47\)
entry of Table~\ref{tab:primes}, since \(U_6(46)=11<23/2\).

In fact we obtain collisions on every finite extension. Put
\(F=B_0+B_1=X^6+X^3+X\), so \(W=F+\wpas(X^3)\).
For \(k_*=\lceil46/6\rceil=8\) the deficit \(48-46=2\) cannot be
formed from \(3\) and \(5\), the possible positive deficits from
degree six. For \(F^9\) the deficit \(54-46=8\) is uniquely \(3+5\).
Hence
\[
 [X^{46}]F^8=0,\qquad [X^{46}]F^9=9\cdot8=25\quad\text{in }\F_{47}.
\]
For \(j<8\) we have \(6j<46\), so the least exponent is \(K=9\).
Lemma~\ref{lem:moment} gives \(v(S_{\F_{47}}(F))=9\) with
\(v(\zeta_{47}-1)=1\), and Corollary~\ref{cor:slope} gives first slope
\(9/46\). Thus Corollary~\ref{cor:ground} applies even though
\(H_6(F)=0\).

Table~\ref{tab:primes} records the primes below the quadratic bound
covered by Corollary~\ref{cor:extended} for \(2\le r\le15\). For instance,
\(r=5,\ p=29\) gives \(U_5(28)=8<84/10\). Corollary~\ref{cor:range}
then excludes reduced degree five over \(\F_{29^2}\), since \(5\mid29^2-1\).
The middle column tests both inequalities in
\(\eqref{eq:integer}\). The last column lists the remaining primes
with \(r\mid p-1\). In either column Corollary~\ref{cor:extended}
requires \(\gcd(r,q-1)>1\). A dash denotes an empty list.


\begin{table}[!htbp]
\caption{Primes \(r<p<2(r-1)^2+1\) covered by Corollary~\ref{cor:extended},
for \(2\le r\le15\).}\label{tab:primes}
\centering\small
\begin{tabular}{@{}r@{\qquad}l@{\qquad}l@{}}
\toprule
\(r\) & \eqref{eq:integer} at \(s=r\) & Additional primes \(p\equiv1\pmod r\)\\
\midrule
\(2\)  & ---           & ---\\
\(3\)  & ---           & \(7\)\\
\(4\)  & ---           & \(5,13,17\)\\
\(5\)  & \(29\)        & \(11,31\)\\
\(6\)  & \(47\)        & \(7,13,19,31,37,43\)\\
\(7\)  & \(67\)        & \(29,43,71\)\\
\(8\)  & ---           & \(17,41,73,89,97\)\\
\(9\)  & ---           & \(19,37,73,109,127\)\\
\(10\) & \(149,157\)   & \(11,31,41,61,71,101,131,151\)\\
\(11\) & \(193,197\)   & \(23,67,89,199\)\\
\(12\) & \(227,239\)   & \(13,37,61,73,97,109,157,181,193,229,241\)\\
\(13\) & \(271,281,283\) & \(53,79,131,157\)\\
\(14\) & \(331\)       & \(29,43,71,113,127,197,211,239,281,337\)\\
\(15\) & \(373,383,389\) & \(31,61,151,181,211,241,271,331\)\\
\bottomrule
\end{tabular}
\end{table}

\subsection{Degrees realized by explicit polynomials}\label{sec:degrees}
The companion manuscript~\cite[Theorem~1.1 and
Corollary~1.2]{Sharp} gives the sharp uniform range \(p>2r-1\) for
Conjecture~6.6 and, for \(p\ge5\), the following list of exceptional
reduced degrees \(1<r<p\):
\begin{equation}
 \{\,r:1<r<p,\ \gcd(r,q-1)=1\,\}
  \ \cup\
 \{\,p-d:d\mid p-1,\ 1<d<p-1\,\}.                            \label{eq:sharp}
\end{equation}
Its exclusion of degrees outside \eqref{eq:sharp} invokes the
monodromy theorem of Fried, Guralnick and Saxl~\cite{FGS}. The
factorization theorem above gives a classification-free exclusion in
its stated range. The two families in \eqref{eq:sharp} admit direct
constructions for every \(k\).

The first set is realized by the monomials in the proof of
Corollary~\ref{cor:range}. For the second set, take a nontrivial
proper divisor \(d\mid p-1\), set \(e=(p-1)/d\), and choose a
generator \(a\in k^\times\). Put
\[
              W_{d,a}(X)=X(X^d-a)^e,\qquad
              W_{d,a}(X^e)=(X^p-aX)^e .
\]
The second identity identifies Dickson's subadditive family.
Klyachko's classical classification also covers degree \(p\)
~\cite{Kly,GRZ}. For the broader affine case see Guralnick and
M\"uller~\cite{GM}. The two highest terms are \(X^p-eaX^{p-d}\). The first reduces
to \(X\), so \(\delta(W_{d,a})=p-d\). We verify exceptionality
directly. If \(a\) is a \(d\)-th power in \(E=k_n\), a nonzero
root of \(X^d-a\) collides with zero. Otherwise, write an input
in a fixed coset of \((E^\times)^e\) as \(cu^e\). Then
\[
                      W_{d,a}(cu^e)=c(c^d u^p-au)^e .
\]
The additive map \(u\mapsto c^d u^p-au\) has zero kernel, since a
nonzero kernel element gives \(a=(cu^e)^d\). This map is a
bijection and commutes with the \(e\)-th roots of unity, which
belong to \(\F_p^\times\). It therefore permutes their orbits on
\(E^\times\), proving that \(W_{d,a}\) permutes each coset.
Since \(a^{(q-1)/d}\) has order \(d\) and
\((q^n-1)/(q-1)\equiv n\pmod d\), the generator \(a\) is a
\(d\)-th power in \(k_n\) exactly when \(d\mid n\).
Thus infinitely many of the \(k_n\) are permuted.

This family also shows why the implication \(H_r(f)\ne0\) in
Corollary~\ref{cor:ground} can fail at \(r=p-2\) for every \(p\ge5\).
Take \(q>p\), \(d=2\), \(e=(p-1)/2\), and a generator \(a\in k^\times\).
Set \(f=W_{2,a}-\wpas(X)\). Then \(\deg f=p-2\), \(k_*=2\), and
\(f+\wpas(X)=W_{2,a}\) permutes \(k\) because \(a\) is a nonsquare.
Modulo \(X^p\) we have \(f\equiv W_{2,a}+X\). Using
\((T-a)^{p-1}=\sum_{j=0}^{p-1}a^{p-1-j}T^j\) in \(W_{2,a}^2\), we get
\[
 [X^{p-1}]f^2=a^{e+1}-2ea=a(a^e+1)\ne0.
\]
Indeed, \(a^e=-1\) would give \(a^{p-1}=1\), whereas \(a\) has order
\(q-1>p-1\). One may also require \(p-2\mid q-1\) by choosing the
extension degree to be a multiple of \(\ord_{p-2}(p)\).

\subsection{Sharpness in degree three and at the linear endpoint}

For \(r=3\), the divisibility \(3\mid p-1\) covers \(p=7\) and \eqref{eq:bound} covers
\(p\ge11\). At \(p=5\), take \(E=\F_{25}=\F_5(u)\) with \(u^2=2\).
Here \(u^{12}=-1\), so \(u\) is nonsquare precisely in the odd-degree
extensions of \(E\). By the coset argument with \(d=e=2\),
\[
   W=X(X^2-u)^2=F+\wpas(X),\qquad F=-2uX^3+3X,
\]
permutes every such extension. Thus \(W\) is an exceptional perturbation
of a cubic over \(E\) with \(3\mid25-1\), proving that \(p>5\) is sharp.
At the cutoff in Lemma~\ref{lem:moment}, trace invariance gives
\(S_E(F)=S_E(W)=0\), although
\[
 [X^4]F=0,\qquad [X^4]F^2=3u\ne0,\qquad
 K=2=\frac{3(p-1)}{2s}\quad(s=3).
\]

Wan credits Zhiguo Ding with the case \(e=2\) in
\cite[Example~6.4, p.~14]{Wan}. Taking \(p=q=7,\ d=3,\ a=3\) gives
\[
  X(X^3-3)^2=X^7+X^4+2X
     =\bigl(X^4+3X\bigr)+\wpas(X).
\]
Its reduced degree is \(4\), \(\gcd(4,6)=2\), and it permutes
\(\F_{7^n}\) exactly when \(3\nmid n\). Thus the obstruction can
fail at equality \(p=2r-1\).

\subsection{Necessary conditions in the remaining range}

Suppose \(P\) is exceptional with \(r=\delta(P)>1\), \(\gcd(r,q-1)>1\),
and \(2r-1<p<2(r-1)^2+1\). Lemma~\ref{lem:right}
gives \(P=c+W(g)\), \(W=\sum_i B_i^{p^i}\), with \(g,W\) exceptional and
\(s=\max_i\deg B_i\) dividing \(r\). The case \(s=1\) would give
\(\deg g=r\), contrary to the difference-curve argument. Hence \(s\ge2\).
By Corollary~\ref{cor:divides} and Proposition~\ref{prop:scalar}, \(s\nmid N\)
and \eqref{eq:integer} fails at \(s\).
For \(V=\operatorname{span}_{\bar k}\{B_0,\ldots,B_\ell\}\) and
\(k_*=\lceil N/s\rceil\), we have
\[
      [X^N]B^j=0 \qquad
      \text{for every \(B\in V\) and every integer \(k_*\le j<3N/(2s)\).}
\]
Otherwise \([X^N](\sum_i T_iB_i)^j\) would be nonzero, and \(j<p\) would
allow the scalar specialization of Proposition~\ref{prop:scalar}, giving
collisions on all sufficiently large extensions. Since \(p>2s-1\), the
interval contains \(k_*\), so \(V\) lies in the hypersurface \([X^N]B^{k_*}=0\).

For \(r=4\), the divisibility \(4\mid p-1\) covers \(p=13,17\) and \eqref{eq:bound}
covers \(p\ge19\). Above \(7\), only \(p=11\) lies outside the uniform
criterion, and then \(s=4\). For a quartic \(f=\sum a_iX^i\) over
\(\F_{11^m}\), Corollary~\ref{cor:ground} applies whenever
\([X^{10}]f^3=3a_4(a_4a_2+a_3^2)\ne0\).
For \(B_0=X^4,\ B_1=X\), the only exponent to test is \(j=3\).
Every \((aX^4+bX)^3\) is supported on \(\{3,6,9,12\}\), so the vanishing
condition holds on \(V\). Yet \(W=X^4+X^{11}\) has \(W(0)=W(-1)=0\).

For \(p\ge5\), a classification-free proof of the full list
\eqref{eq:sharp} would follow by showing that whenever \(P\) is
exceptional with \(1<r=\delta(P)<p\) and \(\gcd(r,q-1)>1\), the
integer \(p-r\) is a nontrivial proper divisor of \(p-1\). Such a
divisor is at most
\((p-1)/2\), so this implication would also give the uniform threshold
\(p>2r-1\). Theorem~\ref{th:factor} establishes the exclusion when
\(r\mid p-1\) or when \eqref{eq:integer} holds at \(r\).

\section*{Acknowledgements}
We thank Prof.~Zhiguo Ding and Prof.~Daqing Wan for various suggestions and stimulating discussions, and we thank Prof.~Ye Tian for his consistent support and encouragement. Xu Song is also very grateful to Prof.~Genkai Zhang for his kind hospitality.

Xu Song is partially supported by Doctor Foundation of Hebei Normal University (No. L2024B02) and the 111 Center (Grant No. D26018). Wei Xiong is partially supported by the National Natural Science Foundation of China (No. 12571010 ).

\section*{Declaration of generative AI and AI-assisted technologies in the writing process}
OpenAI's ChatGPT was used in developing the argument and drafting the
manuscript. Anthropic's Claude contributed the draft
reports. Responsibility for the results, citations, and final text rests with the human authors.


\end{document}